\documentclass[11pt,reqno]{amsart}
\usepackage{amsmath,amssymb,amsthm,mathtools}
\usepackage[margin=1.15in]{geometry}
\usepackage[hidelinks]{hyperref}
\hypersetup{pdftitle={Asymptotic bounds for logarithmic coefficients of close-to-convex functions},pdfauthor={Vasudevarao Allu}}
\newtheorem{theorem}{Theorem}[section]
\newtheorem{lemma}[theorem]{Lemma}
\newtheorem{corollary}[theorem]{Corollary}
\theoremstyle{definition}
\newtheorem{conjecture}[theorem]{Conjecture}
\theoremstyle{remark}
\newtheorem{remark}[theorem]{Remark}
\newcommand{\D}{\mathbb D}
\newcommand{\T}{\mathbb T}
\newcommand{\K}{\mathcal K_0}
\newcommand{\Pclass}{\mathcal P}
\newcommand{\Sstar}{\mathcal S^*}
\newcommand{\avg}[1]{\left\langle #1\right\rangle}
\newcommand{\Rea}{\operatorname{Re}}
\newcommand{\Ima}{\operatorname{Im}}
\newcommand{\dd}{\,d}

\newcommand{\Cupper}{C_{\mathrm{up}}}
\numberwithin{equation}{section}
\allowdisplaybreaks[2]
\title[Asymptotic bounds for logarithmic coefficients]{Asymptotic bounds for logarithmic coefficients of close-to-convex functions}
\author[V. Allu]{Vasudevarao Allu}
\address{Department of Mathematics, School of Basic Sciences,\newline Indian Institute of Technology Bhubaneswar, Odisha, India}
\email{avrao@iitbbs.ac.in}
\begin{document}
\begin{abstract}
For a normalized univalent (i.e., one-to-one) function $f$ in the unit disk $\D$, let $\gamma_n(f)$ denote the logarithmic coefficients defined by
\[
\log\frac{f(z)}{z}=2\sum_{n=1}^{\infty}\gamma_n(f)z^n.
\]
Let $\K$ denote the class of normalized close-to-convex functions with argument zero, that is, functions $f$ for which $\Rea(zf'(z)/g(z))>0$ in $\D$ for some normalized starlike function $g$. Thomas [\emph{Proc. Amer. Math. Soc.} \textbf{144} (2016), 1681--1687] obtained bounds for the initial logarithmic coefficients; Ali and Vasudevarao [\emph{Proc. Amer. Math. Soc.} \textbf{146} (2018), 1131--1142; published online in 2017] subsequently refined the third coefficient estimate. In the present paper we turn to the asymptotic problem. Putting $M_n=\sup_{f\in\K}|\gamma_n(f)|$, we show that the exact order of growth of $M_n$ is $(\log n)/n$. In particular, the logarithmic factor cannot be dispensed with in a uniform estimate, even when the associated starlike function is the Koebe function. For each $s\in(0,1)$, a suitable discretization of the Herglotz measure of $(1-z)^{-s}$ gives explicit functions $f_n\in\K$ for which
\[
 n\gamma_n(f_n)=\frac{(1+s)\cos(\pi s/2)}{\pi}\log n+O(1).
\]
A matching estimate holds for a family of measures obtained by angular displacements of order $1/n$. A weighted Dirichlet integral and an area representation of an oscillatory Fourier term yield
\[
 0.368749479150\ldots\le\liminf_{n\to\infty}\frac{nM_n}{\log n}
 \le\limsup_{n\to\infty}\frac{nM_n}{\log n}\le0.467291406664\ldots.
\]
These results give explicit constants on both sides of the asymptotic problem and exhibit the role of the Herglotz measure in attaining logarithmic growth. The exact limiting constant for the whole class $\K$ remains undetermined.
\end{abstract}
\maketitle

\section{Introduction}
Let $\mathcal A$ denote the class of analytic functions $f$ in the unit disk $\D=\{z\in\mathbb C:|z|<1\}$ with the normalization $f(0)=0=f'(0)-1$, and let $\mathcal S$ denote the subclass of $\mathcal A$ consisting of univalent (i.e., one-to-one) functions. As usual, $\Sstar$ denotes the class of starlike functions in $\mathcal A$, characterized by $\Rea(zg'(z)/g(z))>0$ in $\D$, and $\Pclass$ the class of analytic functions $p$ in $\D$ with $p(0)=1$ and $\Rea p(z)>0$ in $\D$. A function $f\in\mathcal A$ is said to be close-to-convex with argument zero if there exists a function $g\in\Sstar$ such that
\begin{equation}\label{rep}
 zf'(z)=g(z)p(z),\qquad p\in\Pclass.
\end{equation}
Let $\K$ denote the class of all such functions. It is well known that $\K\subset\mathcal S$; see \cite{Duren}.

For $f\in\mathcal S$, the logarithmic coefficients $\gamma_n(f)$ are defined by
\begin{equation}\label{logcoeff}
 \log\frac{f(z)}z=2\sum_{n=1}^{\infty}\gamma_n(f)z^n,\qquad z\in\D,
\end{equation}
where the logarithm is chosen to vanish at the origin. For the Koebe function $k(z)=z/(1-z)^2$, expansion of $-2\log(1-z)$ gives $\gamma_n(k)=1/n$. More generally, if $g\in\Sstar$, then $zg'(z)/g(z)\in\Pclass$. Differentiating the logarithmic expansion and using the coefficient estimate for a function of positive real part, we see that $2n|\gamma_n(g)|\le2$, and hence $|\gamma_n(g)|\le1/n$. Girela \cite{Girela} showed that this inequality fails for the class of close-to-convex functions.

The estimates of the initial logarithmic coefficients of close-to-convex functions have received considerable attention. In particular, Thomas \cite{Thomas} obtained the estimate $|\gamma_3|\le7/12$ when the second coefficient of the associated starlike function is real. Ali and Vasudevarao \cite{Ali} showed that the proposed equality case does not exist, improved the estimate for the whole class $\K$, and obtained a sharp estimate for a subclass associated with the Koebe function. For further estimates of the initial logarithmic coefficients, we refer to \cite{AliB,Kumar}.

The corresponding problem for large $n$ is of a different nature. Relevant work on asymptotic estimates includes that of Elhosh \cite{Elhosh} and Ye \cite{Ye}; the latter obtained an upper estimate of order $(\log n)/n$ for close-to-convex functions. Thomas \cite[Remark 2]{Thomas} observed that the precise order of growth was not known. Here we study the extremal problem for each index $n$ in the class $\K$.

We are concerned with the sequence
\begin{equation}\label{Mn}
 M_n=\sup\{|\gamma_n(f)|:f\in\K\}.
\end{equation}
Let
\begin{equation}\label{cs}
 C(s)=\frac{(1+s)\cos(\pi s/2)}{\pi},\quad 0\le s\le1,\qquad
 C_*=\max_{0\le s\le1} C(s).
\end{equation}
To obtain a lower estimate with an explicit constant, we shall work with the Koebe function as the associated starlike function. We introduce a family of Herglotz measures for which the leading term can be determined exactly.

Let $\T=\partial\D=\{z\in\mathbb C:|z|=1\}$ denote the unit circle. We identify a measure on $\T$ with its angular representative, taking $-\pi$ and $\pi$ to represent the same point. For a probability measure $\nu$ on $\T$, put
\begin{equation}\label{pnu}
 p_\nu(z)=\int_{-\pi}^{\pi}\frac{1+ze^{-i\theta}}{1-ze^{-i\theta}}\dd\nu(\theta),
 \qquad F_\nu(z)=\int_0^z\frac{p_\nu(t)}{(1-t)^2}\dd t.
\end{equation}
By the Herglotz representation theorem, every member of $\Pclass$ has the first representation in \eqref{pnu} for a unique probability measure on $\T$. In particular, $p_\nu\in\Pclass$, and differentiation of the second formula gives $zF_\nu'=kp_\nu$. Thus $F_\nu\in\K$. For $0<s<1$, let $\mu_s$ be the Herglotz measure of $(1-z)^{-s}$, namely,
\begin{equation}\label{mu}
 \dd\mu_s(\theta)=w_s(\theta)\frac{\dd\theta}{2\pi},\qquad
 w_s(\theta)=\Rea(1-e^{i\theta})^{-s}.
\end{equation}
For a fixed $A>0$ and an integer $n\ge1$, denote by $\mathcal M_n(s,A)$ the set of probability measures $\nu$ for which there is a probability measure $\pi_\nu$ on $\T\times\T$ with first marginal $\mu_s$ and second marginal $\nu$, supported on
\[
 \{(e^{i\theta},e^{it}):d_{\T}(\theta,t)\le A/n\}.
\]
Here $d_{\T}(\theta,t)=\min_{m\in\mathbb Z}|\theta-t+2m\pi|$ is the angular distance. The condition on the marginals means that the mass of $\mu_s$ is transported to $\nu$ through angular distances not exceeding $A/n$. No assumption of absolute continuity is made on $\nu$; in particular, the family contains measures supported on finitely many points.

The following theorem shows that the scale $1/n$ for the displacement is sufficient to preserve the leading upper estimate and, at the same time, allows the phases of the individual contributions to be aligned. This will give the desired lower estimate for $M_n$.

\begin{theorem}\label{thm_transport}
Let $0<s<1$ and $A>0$. Uniformly for $\nu\in\mathcal M_n(s,A)$,
\begin{equation}\label{transport_upper}
 n|\gamma_n(F_\nu)|\le C(s)\log n+O_{s,A}(1),\qquad n\to\infty.
\end{equation}
If $A\ge2\pi$, there exists a sequence $\mu_n\in\mathcal M_n(s,A)$ of finitely supported symmetric measures such that
\begin{equation}\label{transport_lower}
 n\gamma_n(F_{\mu_n})=C(s)\log n+O_s(1).
\end{equation}
In particular,
\begin{equation}\label{lowerlimit}
 \liminf_{n\to\infty}\frac{nM_n}{\log n}\ge C_*=0.368749479150\ldots.
\end{equation}
\end{theorem}

For a universal upper estimate, the logarithmic growth must be controlled independently of the Herglotz measure and the choice of the associated starlike function. For this purpose, for $0\le\lambda\le1$ define
\begin{equation}\label{chi_def}
 \alpha_\lambda=\arccos\lambda,\qquad
 \chi_\lambda(t)=\begin{cases}
 \sin t,&0\le t\le\alpha_\lambda,\\
 \sin\alpha_\lambda+\lambda(t-\alpha_\lambda),&t\ge\alpha_\lambda,
 \end{cases}
\end{equation}
with the extension to $t<0$ given by oddness. Set
\begin{equation}\label{Clambda}
 C_\lambda=\frac{2}{\pi}\max_{0\le t\le\pi}(1-t/\pi)\chi_\lambda(t).
\end{equation}
In particular $C_0=C_*$ and $C_1=1/2$. For $0<\lambda<1$ and $u>0$, put
\begin{equation}\label{Kup}
 K_\lambda(u)=\frac{1-\lambda}{eu}\exp\left(-\frac{u\lambda}{1-\lambda}\right).
\end{equation}

The parameter $\lambda$ determines the weight in the Dirichlet integral, whereas $u$ will describe the radius at which the Fourier coefficient is estimated. The ensuing result provides a family of explicit upper constants valid for the whole class $\K$.
\begin{theorem}\label{thm_universal}
For each $0<\lambda<1$ and $u>0$,
\begin{equation}\label{universal}
 \limsup_{n\to\infty}\frac{nM_n}{\log n}
 \le \frac{C_\lambda+K_\lambda(u)/2}{e^{-u}+K_\lambda(u)}.
\end{equation}
In particular, on taking $\lambda=11/20$ and $u=57/500$, the right-hand side of \eqref{universal} equals $\Cupper=0.467291406664\ldots$.
\end{theorem}

Combining Theorems \ref{thm_transport} and \ref{thm_universal}, we obtain
\begin{equation}\label{bracket}
 C_*\le\liminf_{n\to\infty}\frac{nM_n}{\log n}
 \le\limsup_{n\to\infty}\frac{nM_n}{\log n}\le \Cupper.
\end{equation}
In particular, $M_n\asymp(\log n)/n$.

The significance of \eqref{bracket} lies in the fact that the logarithmic loss in the known upper estimate is genuine. In the starlike class the Koebe function has logarithmic coefficients of modulus $1/n$; in $\K$, however, the same associated starlike function permits coefficients of order $(\log n)/n$ when its Carath\'eodory factor varies with $n$. Theorem~\ref{thm_transport} exhibits this phenomenon by an explicit construction and determines the sharp leading constant within the displaced-measure family. Theorem~\ref{thm_universal}, on the other hand, places a quantitative restriction on the contribution of arbitrary Carath\'eodory factors and arbitrary starlike associates. Together the results considerably narrow the asymptotic extremal problem, while leaving a definite question concerning the leading constant. It should be emphasized that the functions constructed in Theorem~\ref{thm_transport} depend on $n$. No assertion is made here about logarithmic growth for the coefficients of a single fixed function, nor do the inequalities in \eqref{bracket} imply the existence of the limit.

The paper is organized as follows. Section~\ref{sec_comparison} is devoted to a comparison of Herglotz measures and the resulting reduction of the logarithmic coefficient to a linear functional of the measure. In Section~\ref{sec_discretization} we evaluate this functional and construct the measures that give sharpness in Theorem~\ref{thm_transport}. The weighted Dirichlet inequality needed for the universal estimate is established in Section~\ref{sec_dirichlet}; we also determine the sharp asymptotic constant of the associated positive integral. In Section~\ref{sec_oscillatory} we derive an area representation of the oscillatory term and prove Theorem~\ref{thm_universal}. The question of the exact asymptotic constant is taken up in the concluding section.

\section{A comparison estimate for Herglotz measures}\label{sec_comparison}
Throughout this section and Section~\ref{sec_discretization}, $s\in(0,1)$ and $A>0$ are fixed. Constants with subscripts may depend on these parameters, but not on $n$ or on $\nu\in\mathcal M_n(s,A)$. We use $[z^n]h$ for the coefficient of $z^n$ in the Taylor expansion of $h$ at the origin. The notation $X\asymp Y$ for nonnegative quantities means that $cY\le X\le CY$ with strictly positive constants $c,C$ independent of the variables under consideration. All powers of $1-z$ use the principal branch in the right half-plane.

For the measure \eqref{mu}, direct integration gives
\begin{equation}\label{background}
 p_s(z)=(1-z)^{-s},\qquad f_s(z)=F_{\mu_s}(z)=\frac{(1-z)^{-1-s}-1}{1+s}.
\end{equation}
We first justify the formula for the measure in \eqref{mu}. Since $|\arg(1-z)|<\pi/2$ in $\D$, we have $p_s(0)=1$ and $\Rea p_s(z)>0$. Furthermore,
\[
 |1-re^{i\theta}|^2=(1-r)^2+4r\sin^2(\theta/2)
 \ge \frac{2\theta^2}{\pi^2},\qquad
 1/2\le r<1,\quad |\theta|\le\pi.
\]
It follows that $|p_s(re^{i\theta})|\le C_s|\theta|^{-s}$ for $\theta\ne0$, and the majorant is integrable since $s<1$. If $\mu$ is the representing measure of $p_s$, the measures $\Rea p_s(re^{i\theta})\dd\theta/(2\pi)$ converge weakly to $\mu$ as $r\to1^-$, by the approximate identity property of the Poisson kernel. On the other hand, dominated convergence shows that these measures converge to $w_s(\theta)\dd\theta/(2\pi)$. This proves that $\mu=\mu_s$. By factoring $1-e^{i\theta}$, we have
\begin{equation}\label{density}
 w_s(\theta)=|1-e^{i\theta}|^{-s}
 \cos\left(s\left(\frac\theta2-\frac\pi2\operatorname{sgn}\theta\right)\right)
 \quad (0<|\theta|\le\pi).
\end{equation}
In particular, $w_s(\theta)\le C_s|\theta|^{-s}$. Since $|1-e^{i\theta}|=2|\sin(\theta/2)|=|\theta|(1+O(\theta^2))$ and the cosine factor in \eqref{density} differs from $\cos(\pi s/2)$ by $O_s(|\theta|)$, we obtain
\begin{equation}\label{densityasymp}
 |1-e^{i\theta}|^{s-1} w_s(\theta)
 =\frac{\cos(\pi s/2)}{|\theta|}+O_s(1),\qquad\theta\to0.
\end{equation}

We first establish an elementary comparison for the Herglotz transforms of two measures. The estimate involves the real part of the original transform and will be useful when integrating to obtain the corresponding close-to-convex functions.
\begin{lemma}\label{kernel}
Let $\mu$ and $\nu$ be probability measures on $\T$ coupled with angular displacement at most $a>0$. If $1-|z|\ge2a$, then
\begin{equation}\label{kernelbound}
 |p_\nu(z)-p_\mu(z)|\le\frac{4a|z|}{1-|z|^2}\Rea p_\mu(z).
\end{equation}
\end{lemma}
\begin{proof}
For $d_{\T}(\theta,t)\le a$, subtraction of the kernels gives
\[
 \left|\frac{1+ze^{-it}}{1-ze^{-it}}-\frac{1+ze^{-i\theta}}{1-ze^{-i\theta}}\right|
 =\frac{2|z||e^{-it}-e^{-i\theta}|}{|1-ze^{-it}|\,|1-ze^{-i\theta}|}.
\]
The assumption on $z$ gives $|1-ze^{-it}|\ge|1-ze^{-i\theta}|-a\ge |1-ze^{-i\theta}|/2$. Hence the last expression is at most $4a|z|/|1-ze^{-i\theta}|^2$. Let $\pi$ be a probability measure on $\T\times\T$ realizing the coupling, with marginals $\mu$ and $\nu$. Integration gives
\begin{align*}
 |p_\nu(z)-p_\mu(z)|
 &\le 4a|z|\int_{\T\times\T}\frac{\dd\pi(\theta,t)}{|1-ze^{-i\theta}|^2}\\
 &=\frac{4a|z|}{1-|z|^2}
       \int_{-\pi}^{\pi}\frac{1-|z|^2}{|1-ze^{-i\theta}|^2}\dd\mu(\theta)\\
 &=\frac{4a|z|}{1-|z|^2}\Rea p_\mu(z),
\end{align*}
which proves \eqref{kernelbound}.
\end{proof}

The kernel estimate also gives a comparison for the functions themselves, with no restriction on the associated starlike function.
\begin{remark}\label{stability}
The preceding estimate has a consequence for an arbitrary associated starlike function, not only the Koebe function. For $g\in\Sstar$, set $F_{\mu,g}(z)=\int_0^z g(t)p_\mu(t)\dd t/t$. If $0<r<1$ satisfies $1-r\ge2a$ and $\varepsilon=4ar/(1-r^2)$, then
\begin{equation}\label{stabilitybound}
 \left|\frac{F_{\nu,g}(z)}{F_{\mu,g}(z)}-1\right|\le\varepsilon,
 \qquad |z|\le r.
\end{equation}
Indeed, for every complex $\omega$ with $|\omega|<1/\varepsilon$, the function $p_\mu+\omega(p_\nu-p_\mu)$ has positive real part in $|z|<r$. The corresponding normalized function $F_{\mu,g}+\omega(F_{\nu,g}-F_{\mu,g})$ is univalent in that disk: after dilation it satisfies \eqref{rep} with the normalized starlike function $g(rz)/r$. The function cannot vanish at a nonzero point of the disk. If the quotient in \eqref{stabilitybound} had modulus greater than $\varepsilon$, a choice of $\omega$ with $|\omega|<1/\varepsilon$ would give a nonzero zero. Continuity gives the assertion on the circle. In the proof of Theorem~\ref{thm_transport}, however, an estimate that also takes account of the angular distance from $1$ is needed.
\end{remark}

The essential difficulty in comparing logarithmic coefficients is that the quotient $k/F_\nu$ depends nonlinearly on $\nu$. The next lemma shows that it can be replaced, for the coefficient of interest, by the fixed quotient $k/f_s$, with an error bounded independently of $n$.
\begin{lemma}\label{approx}
There is a fixed $K>2A$, depending only on $s,A$, such that, for $r=1-K/n$ and all sufficiently large $n$, the functions $F_\nu$ in \eqref{pnu} satisfy
\begin{equation}\label{linearization}
 [z^n]\left(\frac{k}{F_\nu}-\frac{k}{f_s}\right)p_\nu=O_{s,A}(1)
\end{equation}
uniformly for $\nu\in\mathcal M_n(s,A)$.
\end{lemma}
\begin{proof}
By Lemma \ref{kernel} applied with $\mu=\mu_s$ and $a=A/n$, for $|z|\le r$,
\begin{equation}\label{pdiff}
 |p_\nu(z)-p_s(z)|\le\frac{C_{s,A}|z|}{n(1-|z|)}|1-z|^{-s}.
\end{equation}
In the following estimates, $r\ge1/2$, $\delta=1-r$ and $\eta=|1-z|$ for $|z|=r$. If $0\le t\le1$, then
\begin{equation}\label{comparability}
 1-tr\asymp\delta+1-t,\qquad |1-tz|\asymp\eta+1-t.
\end{equation}
Indeed, $1-tr=\delta+r(1-t)$ and $r\ge1/2$. Also, by the triangle inequality,
$|1-tz|\le1-t+t\eta\le1-t+\eta$. The inequality $\Rea(1-z)>0$ gives
\[
 |1-tz|^2\ge(1-t)^2+t^2|1-z|^2.
\]
When $t\ge1/2$, the right side is at least $(1-t+\eta)^2/8$. When $t\le1/2$, use $|1-tz|\ge1-t\ge1/2$ and $\eta\le2$. These observations establish \eqref{comparability} with absolute constants.

Integrating \eqref{pdiff} along $t z$, $0\le t\le1$, we obtain
\begin{align}
 |F_\nu(z)-f_s(z)|
 &\le \frac{C_{s,A}|z|}{n}\int_0^1\frac{\dd u}{(\delta+u)(\eta+u)^{2+s}}\notag\\
 &\le\frac{C_{s,A}|z|}{n\eta^{2+s}}
 \left(1+\log(1+\eta/\delta)\right).\label{fdiff}
\end{align}
For the last inequality in \eqref{fdiff}, the change of variable is $u=1-t$. On the interval $0\le u\le\min(1,\eta)$, the integral is bounded by
\[
 \eta^{-2-s}\int_0^{\min(1,\eta)}\frac{\dd u}{\delta+u}
 \le \eta^{-2-s}\log(1+\eta/\delta).
\]
If $\eta<1$, the remaining portion is at most $\int_\eta^1u^{-3-s}\dd u\le\eta^{-2-s}/(2+s)$. This proves the required bound also when $\eta\ge1$, in which case there is no remaining portion.

The function $z\mapsto(1-(1-z)^{1+s})/z$, extended at $z=0$, is continuous and has no zeros on $\overline\D$. Indeed, away from $z=1$, the equation $(1-z)^{1+s}=1$ requires $\arg(1-z)=0$ since $(1+s)|\arg(1-z)|<\pi$; then $1-z=1$. At $z=0$ the extended value is $1+s$, and at $z=1$ the value is $1$. It follows that
\begin{equation}\label{fslower}
 |f_s(z)|\ge c_s|z||1-z|^{-1-s}\quad(z\in\D).
\end{equation}
Combining \eqref{fdiff} and \eqref{fslower}, we have
\begin{equation}\label{reldiff}
 \left|\frac{F_\nu(z)}{f_s(z)}-1\right|
 \le\frac{C_{s,A}}{n\eta}\left(1+\log(1+\eta/\delta)\right).
\end{equation}
As $\eta\ge\delta=K/n$, set $x=\eta/\delta\ge1$. The right side of \eqref{reldiff} is at most $C_{s,A}(1+\log(1+x))/(Kx)\le C'_{s,A}/K$. Choose $K>2A$ sufficiently large that this quantity is at most $1/2$. Then $|F_\nu(z)|\ge |f_s(z)|/2$ for $|z|=r$. Writing $q_s=k/f_s$ and $q_\nu=k/F_\nu$, we have
\[
 |q_\nu-q_s|=|q_s|\frac{|F_\nu-f_s|}{|F_\nu|}
 \le2|q_s|\left|\frac{F_\nu}{f_s}-1\right|.
\]
By \eqref{fslower}, $|q_s(z)|\le C_s\eta^{s-1}$. Consequently,
\begin{equation}\label{qdiff}
 |q_\nu(z)-q_s(z)|\le\frac{C_{s,A}\eta^{s-1}}{n\eta}
       \left(1+\log(1+\eta/\delta)\right).
\end{equation}
We also have $|p_\nu(z)|\le C_{s,A}\eta^{-s}$ by \eqref{pdiff}. Hence
\[
 |(q_\nu-q_s)p_\nu|(z)\le\frac{C_{s,A}}{n\eta^2}
       \left(1+\log(1+\eta/\delta)\right).
\]
Since $|1-re^{i\theta}|\asymp\delta+|\theta|$ for $|\theta|\le\pi$, integration gives
\begin{align*}
 \frac1{2\pi}\int_{-\pi}^{\pi}|(q_\nu-q_s)p_\nu|(re^{i\theta})\dd\theta
 &\le\frac{C_{s,A}}{n\delta}\int_0^{\pi/\delta}\frac{1+\log(2+t)}{(1+t)^2}\dd t\\
 &\le\frac{C'_{s,A}}{K}.
\end{align*}
The integral on the right is bounded independently of $n$, since $(1+\log(2+t))/(1+t)^2$ is integrable on $[0,\infty)$. Moreover, for $n\ge2K$ we have $-n\log(1-K/n)\le2K$ and hence $r^{-n}\le e^{2K}$. The functions $q_\nu$ and $q_s$ are analytic in $\D$, their singularities at the origin being removable by normalization, and the denominators have no other zeros by univalence. Cauchy's coefficient formula therefore gives
\[
 \left|[z^n](q_\nu-q_s)p_\nu\right|
 \le r^{-n}\frac1{2\pi}\int_{-\pi}^{\pi}
       |(q_\nu-q_s)p_\nu|(re^{i\theta})\dd\theta
 \le \frac{C'_{s,A}e^{2K}}{K}.
\]
Since $K$ was fixed independently of $n$ and $\nu$, this proves \eqref{linearization}.
\end{proof}

The function $q_s$ admits the decomposition
\begin{equation}\label{qdec}
 q_s(z)=\frac{(1+s)z(1-z)^{s-1}}{1-(1-z)^{1+s}}
       =(1+s)(1-z)^{s-1}+R_s(z).
\end{equation}
We have $|R_s(z)|\le C_s|1-z|^s$ in $\D$. To see this near $z=1$, write the difference of the two factors multiplying $(1+s)(1-z)^{s-1}$ as
\[
 \frac{-(1-z)+(1-z)^{1+s}}{1-(1-z)^{1+s}}.
\]
Away from $z=1$, the quotient has only a removable singularity at $z=0$, by the argument used in \eqref{fslower}. Therefore $R_s$ is bounded on the remaining compact part of $\overline\D$. On the circle used in Lemma \ref{approx} we have $|R_s p_\nu|\le C_{s,A}$, and consequently $|[z^n]R_s p_\nu|\le C'_{s,A}$. Indeed, this last coefficient is bounded by $r^{-n}\max_{|z|=r}|R_sp_\nu|$. Differentiating \eqref{logcoeff} gives
\[
 \frac{zF_\nu'(z)}{F_\nu(z)}
 =1+2\sum_{j=1}^{\infty}j\gamma_j(F_\nu)z^j
 = q_\nu(z)p_\nu(z).
\]
In view of Lemma~\ref{approx} and \eqref{qdec}, we arrive at the useful reduction
\begin{equation}\label{reduction}
 2n\gamma_n(F_\nu)=(1+s)[z^n]\big((1-z)^{s-1}p_\nu(z)\big)+O_{s,A}(1).
\end{equation}
The error term is uniform in $\nu\in\mathcal M_n(s,A)$.

\section{Phase-aligned discretization}\label{sec_discretization}
We now evaluate the coefficient on the right of \eqref{reduction}. The main task is to identify the part of the boundary integral that gives the logarithmic term and to control the error uniformly for all measures in $\mathcal M_n(s,A)$.
Write
\begin{equation}\label{ak}
 (1-z)^{s-1}=\sum_{j=0}^{\infty}a_jz^j,\qquad a_j=\frac{(1-s)_j}{j!},
\end{equation}
where $(b)_j=b(b+1)\dots(b+j-1)$ for $j\ge1$ and $(b)_0=1$. For $j\ge1$,
\[
 a_j=\prod_{\ell=1}^j\left(1-\frac{s}{\ell}\right),
 \qquad
 \log a_j\le -s\sum_{\ell=1}^j\frac1\ell\le -s\log(j+1).
\]
Thus $a_j\le(j+1)^{-s}$, and the recurrence $a_{j+1}/a_j=1-s/(j+1)$ shows that the sequence is monotone decreasing. The integral comparison for the sum of $(j+1)^{-s}$ yields $\sum_{j=0}^{n-1}a_j\le C_s n^{1-s}$.

Let $S_{n-1}(z)=\sum_{j=0}^{n-1}a_jz^j$. For $0<|\theta|\le\pi$, summation by parts and the geometric sum give
\begin{equation}\label{tail}
 |(1-e^{i\theta})^{s-1}-S_{n-1}(e^{i\theta})|
 \le\frac{2a_n}{|1-e^{i\theta}|}\le\frac{C_s n^{-s}}{|\theta|}.
\end{equation}
To see the estimate explicitly, for $m\ge n$ put $G_m=\sum_{j=n}^{m}e^{ij\theta}$. The finite geometric sum gives $|G_m|\le2/|1-e^{i\theta}|$. Summation by parts gives
\[
 \sum_{j=n}^{N}a_je^{ij\theta}
     =a_NG_N+\sum_{m=n}^{N-1}(a_m-a_{m+1})G_m.
\]
The modulus is at most $2a_n/|1-e^{i\theta}|$. Letting $N\to\infty$ is justified by Dirichlet's test; Abel's theorem identifies the boundary value with $(1-e^{i\theta})^{s-1}$. The expansion
\[
 p_\nu(z)=1+2\sum_{m=1}^{\infty}
 \left(\int_{-\pi}^{\pi}e^{-im\theta}\dd\nu(\theta)\right)z^m
\]
follows from the geometric series in the Herglotz representation, with locally uniform convergence. Multiplying with the series in \eqref{ak} and equating the coefficients of $z^n$ gives
\begin{equation}\label{linearcoeff}
 [z^n]\big((1-z)^{s-1}p_\nu(z)\big)
 =a_n+2\int_{-\pi}^{\pi}e^{-in\theta}S_{n-1}(e^{i\theta})\dd\nu(\theta).
\end{equation}

The next lemma isolates the leading boundary integral. In particular, it gives its absolute mass and shows why only the angular phases need to be controlled in the construction of the extremal sequence.
\begin{lemma}\label{master}
Fix $B>2A+2$. For every $\nu\in\mathcal M_n(s,A)$,
\begin{equation}\label{mastereq}
 n\gamma_n(F_\nu)=(1+s)\int_{|\theta|\ge B/n} e^{-in\theta}(1-e^{i\theta})^{s-1}\dd\nu(\theta)+O_{s,A,B}(1).
\end{equation}
Moreover,
\begin{equation}\label{massmoment}
 \int_{|\theta|\ge B/n}|1-e^{i\theta}|^{s-1}\dd\nu(\theta)
 =\frac{\cos(\pi s/2)}{\pi}\log n+O_{s,A,B}(1).
\end{equation}
\end{lemma}
\begin{proof}
We apply the coupling condition first to the small arc containing the singularity at $1$. By \eqref{density},
\[
 \nu\{|\theta|<B/n\}\le\mu_s\{|t|<(B+A)/n\}\le C_{s,A,B} n^{s-1}.
\]
Since $|S_{n-1}(e^{i\theta})|\le C_sn^{1-s}$, the integral of $|S_{n-1}|$ on this arc is $O_{s,A,B}(1)$, even if $\nu$ has an atom at $0$. For paired angles $t,\theta$ with $|\theta|\ge B/n$, the triangle inequality for angular distances gives $\big||t|-|\theta|\big|\le A/n$. Hence
\[
 |t|\ge(B-A)/n,\qquad |t|\le(1+A/B)|\theta|.
\]
We may now apply \eqref{tail} and integrate with respect to the coupling. Using the first marginal and the bound on $w_s$ yields
\[
 \int_{|\theta|\ge B/n}|(1-e^{i\theta})^{s-1}-S_{n-1}(e^{i\theta})|\dd\nu(\theta)
 \le C_{s,A,B}n^{-s}\int_{(B-A)/n}^{\pi}t^{-1-s}\dd t=O(1).
\]
For example, the last one-dimensional integral is bounded by $n^s/(s(B-A)^s)$ before multiplication by $n^{-s}$. Inserting the estimates for the two arcs into \eqref{linearcoeff}, and then into \eqref{reduction}, proves \eqref{mastereq}.

For \eqref{massmoment}, set $v(\theta)=|1-e^{i\theta}|^{s-1}$ for $\theta\ne0$. Differentiating $v(\theta)=(2\sin(\theta/2))^{s-1}$ on $(0,\pi)$ and using evenness gives
\[
 |v'(\theta)|=(1-s)|\cos(\theta/2)|
                (2|\sin(\theta/2)|)^{s-2}
 \le C_s|\theta|^{s-2},\qquad 0<|\theta|\le\pi.
\]
At $\pi$ this derivative is zero, so the same estimate holds along arcs passing across the angular endpoint. In a pair with $|\theta|\ge B/n$, all points of the shorter connecting arc have distance at least $|\theta|-A/n$ from $0$, and this lower bound is comparable to $|t|$ because $B>2A+2$. The mean value estimate along that arc yields $|v(\theta)-v(t)|\le C_{s,A,B}n^{-1}|t|^{s-2}$. Using the density of the first marginal to integrate this error, we obtain
\[
 \frac{C_{s,A}}{n}\int_{(B-A)/n}^{\pi}t^{-2}\dd t=O(1).
\]
The indicators of the sets $|\theta|\ge B/n$ and $|t|\ge B/n$ may differ only if $(B-A)/n\le |t|\le(B+A)/n$. The integral of $v(t)$ on this set against $\mu_s$ is bounded, since $v(t)w_s(t)\le C_s/|t|$ and $B>A$. Hence
\[
 \int_{|\theta|\ge B/n}v(\theta)\dd\nu(\theta)
 =\frac1{2\pi}\int_{B/n\le|t|\le\pi}v(t)w_s(t)\dd t+O(1).
\]
By \eqref{densityasymp}, the last integral is $\cos(\pi s/2)(\log n)/\pi+O(1)$, as required.
\end{proof}

We are now in a position to establish both the upper estimate and the assertion of sharpness in Theorem~\ref{thm_transport}.

\begin{proof}[Proof of Theorem~\ref{thm_transport}]
By \eqref{mastereq} and \eqref{massmoment}, the triangle inequality gives
\[
 n|\gamma_n(F_\nu)|\le \frac{(1+s)\cos(\pi s/2)}{\pi}\log n+O_{s,A}(1),
\]
This proves \eqref{transport_upper}. We shall next choose the displacement so that the terms of the integral in \eqref{mastereq} have nearly the same argument. For small positive $\theta$, the argument of $(1-e^{i\theta})^{s-1}$ tends to $(1-s)\pi/2$. Thus it is natural to select angles for which $n\theta$ equals this limiting argument modulo $2\pi$. The negative angles are treated by reflection.

Put
\begin{equation}\label{phi}
 \phi_s=\frac{(1-s)\pi}{2},\qquad m=\lfloor n/2\rfloor.
\end{equation}
On $[0,\pi]$ consider the complete intervals
\[
 I_j=\left[\frac{2\pi j}{n},\frac{2\pi(j+1)}{n}\right),\quad 0\le j<m.
\]
If $n$ is odd, include the remaining interval $I_m=[2\pi m/n,\pi]$; if $n$ is even, the remaining point is of zero $\mu_s$-mass. For a complete interval, place its mass at
\begin{equation}\label{atomphase}
 \theta_{j,n}=\frac{2\pi j+\phi_s}{n},\qquad b_{j,n}=\frac1{2\pi}\int_{I_j}w_s(t)\dd t.
\end{equation}
In the odd case use the midpoint of $I_m$ for the remaining atom, with the same mass formula. Reflect these atoms and masses across $0$. In this way we define
\begin{equation}\label{atomic}
 \mu_n=\sum_j b_{j,n}\big(\delta_{\theta_{j,n}}+\delta_{-\theta_{j,n}}\big).
\end{equation}
Here $\delta_\vartheta$ denotes the unit point mass at the point $e^{i\vartheta}$. Since $w_s$ is even, $2\sum_j b_{j,n}=1$, so $\mu_n$ is a symmetric probability measure. On each complete interval the distance from $t$ to $\theta_{j,n}$ is at most $2\pi/n$, because $0<\phi_s<\pi/2$; on the possible incomplete interval the same bound holds. The map sending each interval (and its reflection) to its designated atom transports $\mu_s$ to $\mu_n$, showing that $\mu_n\in\mathcal M_n(s,2\pi)$. The associated function is explicitly given by
\begin{equation}\label{extremal}
 f_n(z)=\int_0^z\frac{1}{(1-t)^2}
 \sum_j b_{j,n}\left(\frac{1+te^{-i\theta_{j,n}}}{1-te^{-i\theta_{j,n}}}
                    +\frac{1+te^{i\theta_{j,n}}}{1-te^{i\theta_{j,n}}}\right)\dd t.
\end{equation}
The Carath\'eodory factor of this function is a positive linear combination of Herglotz kernels of total mass one. Thus $f_n(0)=0$, $f_n'(0)=1$, and $zf_n'=kp_{\mu_n}$ with $p_{\mu_n}\in\Pclass$, so $f_n\in\K$. Symmetry implies $f_n(\bar z)=\overline{f_n(z)}$; its Taylor coefficients, and hence its logarithmic coefficients, are real.

For every positive atom belonging to a complete interval,
\[
 \arg(1-e^{i\theta_{j,n}})=\frac{\theta_{j,n}}2-\frac\pi2,
 \qquad e^{-in\theta_{j,n}}=e^{-i\phi_s}.
\]
Since $s-1<0$, the choice of $\phi_s$ leads to the identity
\begin{equation}\label{alignment}
 e^{-in\theta_{j,n}}(1-e^{i\theta_{j,n}})^{s-1}
 =|1-e^{i\theta_{j,n}}|^{s-1}e^{i(s-1)\theta_{j,n}/2}.
\end{equation}
By complex conjugation the same identity holds for the reflected atom. The estimate
\[
 |1-e^{i(s-1)\theta/2}|\,|1-e^{i\theta}|^{s-1}\le C_s |\theta|^s\le C'_s,
 \qquad 0<|\theta|\le\pi,
\]
shows that the exponential factor in \eqref{alignment} can be replaced by $1$ at an integrated error $O_s(1)$. The incomplete interval at $\pi$ in the odd case has mass $O_s(1/n)$ and stays away from $0$, so its contribution is also bounded. Applying Lemma \ref{master} to $\mu_n$ and using \eqref{alignment}, we have
\begin{align*}
 n\gamma_n(f_n)
 &=(1+s)\int_{|\theta|\ge B/n}|1-e^{i\theta}|^{s-1}\dd\mu_n(\theta)+O_s(1)\\
 &=C(s)\log n+O_s(1),
\end{align*}
where $B>4\pi+2$ is fixed. This proves \eqref{transport_lower}. Thus for every $A\ge2\pi$ the estimate \eqref{transport_upper} is sharp in its leading term, in the sense that
\[
 \sup_{\nu\in\mathcal M_n(s,A)}n|\gamma_n(F_\nu)|= C(s)\log n+O_{s,A}(1).
\]
In particular, the coefficient $C(s)$ cannot be decreased in \eqref{transport_upper} when $A\ge2\pi$.

Finally,
\[
 C'(s)=\frac{1}{\pi}\cos(\pi s/2)-\frac{1+s}{2}\sin(\pi s/2).
\]
There is a unique $s_*$ in $(0,1)$ at which $C'(s)=0$, characterized by
\begin{equation}\label{sstar}
 \tan\frac{\pi s_*}{2}=\frac{2}{\pi(1+s_*)}.
\end{equation}
The left side is strictly increasing from $0$ to $\infty$ and the right side is strictly decreasing. The derivative changes sign from positive to negative at $s_*$, so $s_*$ is the unique maximizer. Numerically,
\[
 s_*=0.291547353086811\ldots,\qquad
 C(s_*)=0.368749479150107\ldots.
\]
As $C(s_*)>0$, the logarithmic coefficient of the reflected construction is positive for all sufficiently large $n$. Since $M_n\ge|\gamma_n(f_n)|$, taking $s=s_*$ in \eqref{transport_lower}, dividing by $\log n$ and passing to the lower limit gives \eqref{lowerlimit}.
\end{proof}

\section{A weighted Dirichlet integral}\label{sec_dirichlet}
In this section we return to the full class $\K$. We shall use the argument of the quotient $g/f$ to connect the logarithmic derivative of $f$ with a weighted Dirichlet integral. All the estimates in this section and the next are uniform over pairs $(f,g)$ satisfying \eqref{rep}, unless explicitly indicated otherwise. For $0<r\le1$ let $\D_r=\{z\in\mathbb C:|z|<r\}$. Put
\begin{equation}\label{definitions}
 H=\frac{zf'}f,\quad S=\frac{zg'}g,\quad q=\frac gf,\quad Q=\log q,
 \quad B=\Ima Q,\quad Y=\Ima\log(g/z),
\end{equation}
with the usual extensions at the origin and logarithms vanishing there. Write $S=U+iV$. Then $U>0$, $H=pq=S-zQ'$ and $V=rY_r$ on $|z|=r$, the latter equality following from the Cauchy--Riemann equations applied to $\log(g/z)$.

In order to control the range of $B$, set $l(z)=\int_0^z g(t)\dd t/t$. Since $zl'=g$, we have $1+zl''/l'=zg'/g$; hence $l$ is convex by the analytic characterization of convex functions. Every normalized convex function is starlike of order $1/2$ (see \cite{Duren}); consequently $\Rea(g/l)=\Rea(zl'/l)>1/2$. Further, let $F=f\circ l^{-1}$ on the convex domain $l(\D)$. For $w=l(z)$ we have $F'(w)=f'(z)/l'(z)=p(z)$. The segment $tw$, $0\le t\le1$, lies in $l(\D)$, and $F(0)=0$. It follows for $z\ne0$ that
\[
 \frac{f(z)}{l(z)}=\frac{F(w)}{w}=\int_0^1 F'(tw)\dd t,
 \qquad \Rea\frac{f(z)}{l(z)}>0.
\]
The quotients $g/l$ and $f/l$ extend at $0$ with value $1$. Each admits the principal logarithm in the right half-plane, with imaginary part in $(-\pi/2,\pi/2)$. Since $q=(g/l)/(f/l)$ and $Q(0)=0$, we obtain
\begin{equation}\label{B_range}
 |B(z)|<\pi,\qquad z\in\D.
\end{equation}

For functions on a circle write $\langle v\rangle=(2\pi)^{-1}\int_{-\pi}^{\pi}v(\theta)\dd\theta$. For $0<r<1$ define
\begin{align}
 I(r)&=\avg{|q(re^{i\theta})|\Rea p(re^{i\theta})},\label{Idef}\\
 J_n(r)&=\avg{\overline{H(re^{i\theta})}e^{2iB(re^{i\theta})}e^{-in\theta}}.\label{Jdef}
\end{align}
We suppress the dependence on $(f,g)$ in $I$ and $J_n$ when it causes no ambiguity. On $|z|=r$, since $H=pq$ and $q/\bar q=e^{2iB}$,
\[
 H+\overline H e^{2iB}=pq+q\bar p=2q\Rea p.
\]
Taking the $n$th Fourier coefficient and using the differentiated logarithmic expansion, we have, for $n\ge1$,
\begin{align}
 2n\gamma_n(f)r^n+J_n(r)&=2\avg{q(re^{i\theta})\Rea p(re^{i\theta})e^{-in\theta}},\label{decomp}\\
 n|\gamma_n(f)|r^n&\le I(r)+\tfrac12|J_n(r)|.\label{basicbound}
\end{align}
The positive integral $I$ admits a useful family of estimates, indexed by $\lambda\in[0,1]$ with $\chi_\lambda$ defined by \eqref{chi_def}. In particular, $\chi_1(t)=t$, and $\chi_0(t)$ equals $\sin t$ on $[-\pi/2,\pi/2]$ and is constant on each of the two remaining half lines. For $\lambda\in[0,1]$ these functions satisfy
\begin{equation}\label{chiconstraints}
 \lambda\le\chi_\lambda'(t)\le1,\qquad
 \frac{\chi_\lambda(t)}{\sin t}\ge1,\qquad
 \chi_\lambda(t)\cot t\le1\quad (|t|<\pi),
\end{equation}
with continuous interpretations at $0$. To verify the middle inequality for positive $t$, note that beyond $\alpha_\lambda$ the affine expression is the tangent to $\sin t$ at $\alpha_\lambda$ and lies above $\sin t$ on $[0,\pi]$. For the last inequality use $0\le\chi_\lambda(t)\le t$ on $t\ge0$ and $t\cot t\le1$ for $t\in(0,\pi/2]$; for $t\in(\pi/2,\pi)$ the product is nonpositive. Oddness handles negative $t$.

The following inequality converts the positive integral into an expression involving only gradients of harmonic functions. The lower bound on $\chi_\lambda'$ will later make it possible to retain a portion of the Dirichlet energy that is needed to handle $J_n$.
\begin{lemma}\label{green}
For $0<r<1$ and $\lambda\in[0,1]$,
\begin{equation}\label{greenineq}
 I(r)\le1+\frac1{2\pi}\int_{|z|<r}\chi_\lambda'(B)
  (\nabla B\cdot\nabla Y-|\nabla B|^2)\dd A(z),
\end{equation}
where $\dd A$ denotes ordinary planar area measure.
\end{lemma}
\begin{proof}
On $|z|=r$, the Cauchy--Riemann equations give $zQ'=B_\theta+irB_r$. Since $H=S-zQ'$,
\begin{equation}\label{proj}
 |q|\Rea p=\Rea(He^{-iB})
 =U\cos B+V\sin B-B_\theta\cos B-rB_r\sin B.
\end{equation}
The left side of \eqref{proj} is positive since $\Rea p>0$ and $q\ne0$. Multiplying the right side by $\chi_\lambda(B)/\sin B\ge1$ (with its continuous value at $B=0$) and using $U>0$ gives
\[
 |q|\Rea p\le U+\chi_\lambda(B)V
       -B_\theta\chi_\lambda(B)\cot B-\chi_\lambda(B)rB_r.
\]
To integrate the third term, define
$G_\lambda(t)=\int_0^t\chi_\lambda(v)\cot v\dd v$ for $|t|<\pi$.
The integrand extends continuously at zero, and \eqref{B_range} ensures that $G_\lambda(B(re^{i\theta}))$ is a well-defined differentiable periodic function of $\theta$. The angular integral of its derivative vanishes. Finally, $\langle U\rangle=U(0)=1$ by the mean value property. Thus
\[
 I(r)\le1+\avg{\chi_\lambda(B)V}-\avg{\chi_\lambda(B)rB_r}.
\]
Now $V=rY_r$, and both $B$ and $Y$ are harmonic and smooth on a neighborhood of $\overline{\D_r}$. As the line element on $\partial\D_r$ is $r\dd\theta$, Green's first identity gives
\begin{align*}
 2\pi\avg{\chi_\lambda(B)rY_r}
 &=\int_{\partial\D_r}\chi_\lambda(B)\,\partial_{\boldsymbol n}Y\,\dd\ell
   =\int_{\D_r}\chi_\lambda'(B)\nabla B\cdot\nabla Y\dd A,\\
 2\pi\avg{\chi_\lambda(B)rB_r}
 &=\int_{\partial\D_r}\chi_\lambda(B)\,\partial_{\boldsymbol n}B\,\dd\ell
   =\int_{\D_r}\chi_\lambda'(B)|\nabla B|^2\dd A.
\end{align*}
Here $\boldsymbol n$ is the outward unit normal and $\dd\ell$ denotes arclength. Substitution proves \eqref{greenineq}.
\end{proof}

Let $\eta_j=\gamma_j(g)$, $\Delta_j=\eta_j-\gamma_j(f)$, and write
\begin{align}
 Q(z)&=2\sum_{j\ge1}\Delta_j z^j,\qquad \log(g(z)/z)=2\sum_{j\ge1}\eta_j z^j,\notag\\
 D(r)&=\sum_{j\ge1}j|\Delta_j|^2r^{2j},\qquad E(r)=\sum_{j\ge1}j|\eta_j|^2r^{2j}.\label{DE}
\end{align}
By the Herglotz representation, $|\eta_j|\le1/j$. In particular
\begin{equation}\label{Ebound}
 E(r)\le\log\frac1{1-r^2}.
\end{equation}
Taking $\lambda=1$ in \eqref{greenineq} and using Parseval's identity gives
\begin{equation}\label{basicenergy}
 I(r)+2D(r)\le1+2\Rea\sum_{j\ge1}j\Delta_j\overline{\eta_j}r^{2j}.
\end{equation}
For clarity, the two Dirichlet identities are
\begin{align*}
 \frac1\pi\int_{\D_r}|\nabla B|^2\dd A
   &=4\sum_{j\ge1}j|\Delta_j|^2r^{2j}=4D(r),\\
 \frac1\pi\int_{\D_r}\nabla B\cdot\nabla Y\dd A
   &=4\Rea\sum_{j\ge1}j\Delta_j\bar\eta_j r^{2j}.
\end{align*}
Indeed, for analytic functions $Q$ and $L=\log(g/z)$ the Cauchy--Riemann equations give $|\nabla B|^2=|Q'|^2$ and $\nabla B\cdot\nabla Y=\Rea(Q'\overline{L'})$. Orthogonality of monomials on disks and the integral $\int_{\D_r}|z|^{2j-2}\dd A=\pi r^{2j}/j$ give the identities. By Cauchy--Schwarz, the sum on the right of \eqref{basicenergy} is at most $2\sqrt{D(r)E(r)}$ in modulus after multiplication by $2$. Since $I(r)>0$, we have $2D(r)\le1+2\sqrt{D(r)E(r)}\le1+D(r)+E(r)$, and therefore
\begin{equation}\label{Denergy}
 D(r)\le1+E(r).
\end{equation}

We shall need the following estimate with the sharp leading constant of the weighted integral. The long, thin region that will arise under logarithmic coordinates suggests first considering harmonic functions on a periodic strip. For a harmonic function $b$ on a planar region $\Omega$, put
\begin{equation}\label{En}
 \mathcal E_\lambda(b;\Omega)=\int_\Omega\chi_\lambda'(b)(-2b_y-|\nabla b|^2)\dd x\dd y.
\end{equation}
By \eqref{chiconstraints}, the integrand is bounded above by $1$, since $-2b_y-|\nabla b|^2=1-b_x^2-(b_y+1)^2$.

In the following lemma, the estimate is expressed solely in terms of the width of the strip and the weight $\chi_\lambda$. Its proof makes use of the positivity of the two kernels representing the normal derivative, rather than any bound on the variation of the individual boundary traces.
\begin{lemma}\label{strip}
Let $b$ be a bounded harmonic function, periodic in $x$ of period $P$, on the strip $|y|<W/2$, smooth up to its two edges. If $\mathcal R$ is one period of this strip, then
\begin{equation}\label{stripineq}
 \mathcal E_\lambda(b;\mathcal R)\le4P\max_{0\le t\le W}(1-t/W)\chi_\lambda(t).
\end{equation}
\end{lemma}
\begin{proof}
Let $b_+(x)=b(x,W/2)$ and $b_-(x)=b(x,-W/2)$. We first derive the boundary formulas to be used below. If $K$ is an exponentially decaying kernel on the real line, its $P$-periodization is denoted by $K^{(P)}$, that is,
\[
 K^{(P)}(x)=\sum_{m\in\mathbb Z}K(x+mP).
\]
For a kernel singular at $0$ we use the same notation away from multiples of $P$ and interpret the corresponding singular integrals in the principal value sense.

Translate the strip to $0<y<W$ for the moment. The conformal map $x+iy\mapsto\exp(\pi(x+iy)/W)$ sends the strip onto the upper half-plane, with the lower and upper edges corresponding to the positive and negative real axes, respectively. Transforming the Poisson kernel of the upper half-plane gives the following kernels for the upper and lower edges:
\begin{align*}
 P_+(x,y)&=\frac{\sin(\pi y/W)}
       {2W\big(\cosh(\pi x/W)+\cos(\pi y/W)\big)},\\
 P_-(x,y)&=\frac{\sin(\pi y/W)}
       {2W\big(\cosh(\pi x/W)-\cos(\pi y/W)\big)}.
\end{align*}
For example, for the lower edge the change of variable $t=\exp(\pi x'/W)$ in the upper half-plane kernel produces
\[
 \frac{1}{\pi}\,
 \frac{e^{\pi x/W}\sin(\pi y/W)}{|e^{\pi(x+iy)/W}-e^{\pi x'/W}|^2}
 \,\frac{\pi}{W}e^{\pi x'/W}=P_-(x-x',y).
\]
The computation for the upper edge is identical with $t=-\exp(\pi x'/W)$. The masses of $P_+$ and $P_-$ are $y/W$ and $1-y/W$, respectively. In fact, the harmonic extensions of boundary data $(1,0)$ and $(0,1)$ on the upper and lower edges are precisely the harmonic functions $y/W$ and $1-y/W$. This follows either from the Poisson representation or directly from the linear functions and uniqueness for bounded harmonic functions on the strip.

By the Poisson representation, with periodic kernels we have
\begin{align*}
 b(x,y)-b_+(x)
 &=\int_0^P P_+^{(P)}(x-x',y)
           \big(b_+(x')-b_+(x)\big)\dd x'\\
 &\quad+\int_0^P P_-^{(P)}(x-x',y)
           \big(b_-(x')-b_+(x)\big)\dd x'.
\end{align*}
Here $b(x,y)$ denotes the translated function. We used the fact that the combined mass of the two kernels is one. Put
\[
 K_W(x)=\frac{\pi}{2W^2(\cosh(\pi x/W)+1)},\qquad
 L_W(x)=\frac{\pi}{2W^2(\cosh(\pi x/W)-1)}.
\]
As $h\to0^+$, $P_-(x,W-h)/h\to K_W(x)$ and, for $x\ne0$, $P_+(x,W-h)/h\to L_W(x)$. Dividing the preceding identity by $-h$ with $y=W-h$ and passing to the limit, we obtain the outward normal derivative at the upper edge:
\begin{align}
 \partial_{\boldsymbol n} b_+(x)
 &=\int_0^P K_W^{(P)}(x-x')
                \big(b_+(x)-b_-(x')\big)\dd x'\notag\\
 &\quad+\operatorname{p.v.}\int_0^P L_W^{(P)}(x-x')
                \big(b_+(x)-b_+(x')\big)\dd x'.\label{normal_strip}
\end{align}
For the first term the passage to the limit follows by dominated convergence. For the second, one pairs the terms corresponding to $x'=x\pm t$ on the period, so that the first-order terms in $t$ cancel. Since the boundary trace is smooth, the paired difference is $O(t^2)$. Near $t=0$ the quotient $P_+(t,W-h)/h$ is bounded by $C_W/(t^2+h^2)$ for small $h$. The product with the paired difference is thus bounded, and dominated convergence applies to the symmetrized integral. Away from the singularity there is no difficulty; the periodized tails converge by exponential decay. This justifies the principal value in \eqref{normal_strip}. The bottom-edge formula follows by interchanging $+$ and $-$. We now return to the centered strip. Notice also that
\[
 \int_0^P K_W^{(P)}(x)\dd x
 =\int_{-\infty}^{\infty}K_W(x)\dd x
 =\frac{1}{2W}\int_{-\infty}^{\infty}\frac{\dd t}{\cosh t+1}
 =\frac1W.
\]
In the last step we used $(\cosh t+1)^{-1}=\tfrac12\operatorname{sech}^2(t/2)$.

We turn to the energy estimate. Green's identity and periodicity (which cancels the integrals on the two vertical edges) give
\begin{equation}\label{strip_green}
 \int_{\mathcal R}\chi_\lambda'(b)|\nabla b|^2\dd x\dd y
 =\int_0^P \left(
       \chi_\lambda(b_+)\partial_{\boldsymbol n}b_+
      +\chi_\lambda(b_-)\partial_{\boldsymbol n}b_-\right)\dd x.
\end{equation}
Write
\[
 d_\pm(x,x')=b_\pm(x)-b_\pm(x'),\qquad
 c_\pm(x,x')=\chi_\lambda(b_\pm(x))-\chi_\lambda(b_\pm(x')).
\]
Using the evenness of $L_W^{(P)}$, the same-edge contribution from each trace to the right side of \eqref{strip_green} becomes
\[
 \frac12\int_0^P\int_0^P
 L_W^{(P)}(x-x')d_\pm(x,x')c_\pm(x,x')\dd x'\dd x\ge0.
\]
For this equality one may first omit a symmetric neighborhood of the diagonal and then pass to the limit. The product $d_\pm c_\pm$ is $O(|x-x'|^2)$ near the diagonal (with distance taken modulo $P$), so it cancels the second-order singularity of the kernel. Nonnegativity follows from the monotonicity of $\chi_\lambda$.

For the cross-edge contributions, set
\begin{align*}
 d(x,x')&=b_-(x)-b_+(x'),\
 c(x,x')&=\chi_\lambda(b_-(x))-\chi_\lambda(b_+(x')).
\end{align*}
Upon interchanging $x$ and $x'$ in the upper-edge integral and using the evenness of $K_W^{(P)}$, the sum of the two cross-edge contributions equals
\[
 \int_0^P\int_0^P K_W^{(P)}(x-x')d(x,x')c(x,x')\dd x'\dd x.
\]
Consequently \eqref{strip_green} gives the lower estimate
\begin{equation}\label{strip_cross}
 \int_{\mathcal R}\chi_\lambda'(b)|\nabla b|^2\dd x\dd y
 \ge\int_0^P\int_0^P K_W^{(P)}(x-x')d(x,x')c(x,x')\dd x'\dd x.
\end{equation}
The other term in the energy is
\begin{align*}
 -2\int_{\mathcal R}\chi_\lambda'(b)b_y\dd x\dd y
 &=2\int_0^P\big(\chi_\lambda(b_-(x))-\chi_\lambda(b_+(x))\big)\dd x\\
 &=2W\int_0^P\int_0^P K_W^{(P)}(x-x')c(x,x')\dd x'\dd x,
\end{align*}
where the last equality uses the mass $1/W$ of the cross-edge kernel in both variables. Subtracting \eqref{strip_cross}, we obtain
\begin{align*}
 \mathcal E_\lambda(b;\mathcal R)
 &\le\int_0^P\int_0^P K_W^{(P)}(x-x')\big(2W-d(x,x')\big)
                    c(x,x')\dd x'\dd x\\
 &\le P\sup_{v,w\in\mathbb R}
 \left(2-\frac{v-w}{W}\right)(\chi_\lambda(v)-\chi_\lambda(w)).
\end{align*}
Indeed, the integral of $K_W^{(P)}(x-x')$ over the two variables is $P/W$.

It remains to estimate the last supremum. For $v-w<0$ or $v-w>2W$, the product is nonpositive by monotonicity. Otherwise write $v-w=2t$, where $0\le t\le W$. The derivative $\chi_\lambda'$ is even and nonincreasing on $[0,\infty)$. For fixed $t$, the integral of $\chi_\lambda'$ over an interval of length $2t$ is largest when the interval is centered at the origin. To see this, if $a\ge0$, the derivative with respect to $a$ of $\int_{a-t}^{a+t}\chi_\lambda'(x)\dd x$ is $\chi_\lambda'(a+t)-\chi_\lambda'(a-t)\le0$, because $|a+t|\ge|a-t|$. Evenness gives the other half of the assertion. Consequently
\[
 \chi_\lambda(v)-\chi_\lambda(w)
   \le\int_{-t}^{t}\chi_\lambda'(x)\dd x=2\chi_\lambda(t).
\]
The factor $2-(v-w)/W=2(1-t/W)$ is nonnegative. Hence
\[
 \mathcal E_\lambda(b;\mathcal R)
 \le4P\max_{0\le t\le W}(1-t/W)\chi_\lambda(t),
\]
as required.
\end{proof}

The estimate on a strip can now be transferred to the disk by applying the Herglotz formula to the associated starlike function. Each Herglotz kernel, under the logarithmic change of variable, leads to a strip whose length is asymptotic to $\log(1/(1-r))$. The next lemma makes this argument uniform in the associated function.
\begin{lemma}\label{inner}
For $\lambda\in[0,1]$, uniformly in the admissible pairs $(f,g)$,
\begin{equation}\label{innerbound}
 \frac1{2\pi}\int_{\D_r}\chi_\lambda'(B)(\nabla B\cdot\nabla Y-|\nabla B|^2)\dd A
 \le C_\lambda\log\frac1{1-r}+o\left(\log\frac1{1-r}\right),\quad r\to1^-.
\end{equation}
\end{lemma}
\begin{proof}
The Herglotz representation of $S=zg'/g$ gives a probability measure $\sigma$ on $\T$ satisfying
\[
 S(z)=\int_{\T}\frac{1+\xi z}{1-\xi z}\dd\sigma(\xi).
\]
We have used the representation with $\xi$ rather than its conjugate by reflecting the measure on the circle. Since
\[
 \left(\log(g(z)/z)\right)'=\frac{S(z)-1}{z}
      =2\int_{\T}\frac{\xi}{1-\xi z}\dd\sigma(\xi),
\]
integration from $0$ to $z$ gives $\log(g(z)/z)=-2\int_{\T}\log(1-\xi z)\dd\sigma(\xi)$; the integration under the sign of the integral is justified by uniform bounds on compact subdisks. Thus
\[
 Y(z)=-2\int_\T\arg(1-\xi z)\dd\sigma(\xi).
\]
For each fixed $\xi\in\T$, the conformal variable $w=x+iy=\log(1-\xi z)$ maps $\D_r$ onto a region $\Omega_r$ contained in
\[
 \log(1-r)<x<\log(1+r),\qquad |y|<\pi/2.
\]
The branch of the logarithm is well defined since $\Rea(1-\xi z)>0$. Let $b_\xi(w)=B(\bar\xi(1-e^w))$ and $Y_\xi(z)=-2\arg(1-\xi z)$, so $|b_\xi|<\pi$. For fixed $r<1$, differentiation of the formula for $Y$ under the integral is justified by smoothness and uniform estimates on $\overline{\D_r}$. As $\sigma$ is a probability measure, the integral in \eqref{innerbound}, before division by $2\pi$, equals
\[
 \int_{\T}\left(\int_{\D_r}\chi_\lambda'(B)
       (\nabla B\cdot\nabla Y_\xi-|\nabla B|^2)\dd A(z)\right)
       \dd\sigma(\xi).
\]
Under $w=\log(1-\xi z)$, the function $Y_\xi$ becomes $-2y$. The derivative of a conformal map acts on gradients by a rotation and scaling, and the scaling factors are cancelled by the area Jacobian. Thus the inner integral equals
$\int_{\Omega_r}\chi_\lambda'(b_\xi)(-2(b_\xi)_y-|\nabla b_\xi|^2)\dd x\dd y$.
We may consequently write
\begin{equation}\label{conformal_energy}
 \frac{1}{2\pi}\int_{\D_r}\chi_\lambda'(B)
   (\nabla B\cdot\nabla Y-|\nabla B|^2)\dd A
 =\frac{1}{2\pi}\int_{\T}\mathcal E_\lambda(b_\xi;\Omega_r)\dd\sigma(\xi).
\end{equation}
It suffices to obtain an estimate of $\mathcal E_\lambda(b_\xi;\Omega_r)$ independent of $\xi$ and $b_\xi$. In the rest of this proof we write $b=b_\xi$.

Fix $\varepsilon\in(0,\pi/4)$ and set $W=\pi-2\varepsilon$, $W'=\pi-\varepsilon$. There are numbers $\kappa>1$ and $0<\eta<1$, depending only on $\varepsilon$, such that the rectangle
\[
 \mathcal R'=[\log(\kappa(1-r)),\log\eta]\times[-W'/2,W'/2]
\]
lies in $\Omega_r$ for $r$ sufficiently close to $1$. Indeed, the defining inequality for $\Omega_r$ is
\[
 \cos y>\frac{1-r^2}{2e^x}+\frac{e^x}{2}.
\]
Choose $\kappa,\eta$ so that $1/\kappa+\eta/2<\cos(W'/2)$. The rectangle has length
\[
 P_0=\log\eta-\log(\kappa(1-r))
      =L_r+\log(\eta/\kappa),\qquad L_r=\log\frac1{1-r}.
\]
Let $\mathcal R$ have the same length and be concentric with $\mathcal R'$, of width $W$. Also introduce the constant
\[
 m_\lambda(W)=\max_{0\le t\le W}(1-t/W)\chi_\lambda(t).
\]
We shall apply Lemma~\ref{strip} on this narrower strip, which leaves a fixed positive distance from its horizontal edges to the boundary of $\mathcal R'$.

We explain the use of the periodic strip estimate on this rectangle. Translate the horizontal coordinate to $[0,P_0]$. Extend the top and bottom traces of $b$ on $\mathcal R'$ to continuous periodic functions of period $P_0+2$, by linear interpolation over an interval of length $2$. Their absolute values are bounded by $\pi$. Let $u$ be their bounded periodic harmonic extension to the strip of width $W'$, using the Poisson kernels from the proof of Lemma \ref{strip}. Then $|u|\le\pi$. The difference $b-u$ vanishes on the horizontal edges of $\mathcal R'$. The maximum principle gives
\begin{equation}\label{barrier}
 |b-u|(x,y)\le C_\varepsilon(e^{-c_\varepsilon x}+e^{-c_\varepsilon(P_0-x)})\cos(c_\varepsilon y)
\end{equation}
with $c_\varepsilon>0$ chosen so that $c_\varepsilon W'/2<\pi/2$. Indeed, the right side is harmonic and, with a sufficiently large constant, dominates $|b-u|$ on the two vertical sides. Let $\mathcal R_0=[1,P_0-1]\times[-W/2,W/2]$ for $P_0>2$. Every point of $\mathcal R_0$ is the center of a disk of radius $d_\varepsilon=\min(1/2,\varepsilon/4)$ contained in $\mathcal R'$. The interior gradient estimate for a harmonic function $h$ on a disk of radius $d_\varepsilon$ is $|\nabla h|\le C d_\varepsilon^{-1}\sup|h|$ at the center; this follows by differentiating the Poisson formula on that disk. Apply this to $h=b-u$ and use \eqref{barrier} on the disk. We obtain, on $\mathcal R_0$,
\[
 |\nabla(b-u)(x,y)|\le C_\varepsilon
     \big(e^{-c_\varepsilon x}+e^{-c_\varepsilon(P_0-x)}\big).
\]
Applying the same gradient estimate separately to $b$ and $u$ gives $|\nabla b|+|\nabla u|\le C_\varepsilon$ there, since $|b|,|u|\le\pi$.

The derivative $\chi_\lambda'$ is Lipschitz with Lipschitz constant at most one: it equals $\cos t$ for $|t|\le\alpha_\lambda$ and the constant $\lambda$ beyond, with matching values at the junctions. Thus, writing
$F_\lambda(h)=\chi_\lambda'(h)(-2h_y-|\nabla h|^2)$, we have on $\mathcal R_0$
\[
 |F_\lambda(b)-F_\lambda(u)|
      \le C_\varepsilon\big(|b-u|+|\nabla(b-u)|\big).
\]
Indeed, subtract the products and use the uniform gradient bounds together with $||\nabla b|^2-|\nabla u|^2|\le (|\nabla b|+|\nabla u|)|\nabla(b-u)|$. Integration of the exponential estimate in $x$ over $[1,P_0-1]$ is bounded independently of $P_0$. Hence
\[
 \left|\int_{\mathcal R_0}F_\lambda(b)\dd x\dd y
             -\int_{\mathcal R_0}F_\lambda(u)\dd x\dd y\right|
 \le C_\varepsilon.
\]
Since $F_\lambda(b)\le1$, the contribution from the two excluded end rectangles of $\mathcal R$ is at most $2W$. As $u$ is bounded and harmonic on the wider strip, the interior gradient estimate gives $|\nabla u|\le C_\varepsilon$ on the entire narrower strip. Over one period of length $P_0+2$, the part outside $\mathcal R_0$ has area $4W$; its $u$-energy is bounded in absolute value by $C_\varepsilon$. We may thus use Lemma~\ref{strip}, with $P=P_0+2$, to conclude that
\begin{equation}\label{rect_bound}
 \mathcal E_\lambda(b;\mathcal R)
 \le 4(P_0+2)m_\lambda(W)+O_\varepsilon(1)
 =4P_0m_\lambda(W)+O_\varepsilon(1).
\end{equation}
We used that $m_\lambda(W)$ is bounded independently of $r$, since $0\le\chi_\lambda(t)\le t$ on $[0,W]$. As $\Omega_r$ is contained in a rectangle of width $\pi$ and horizontal length $\log((1+r)/(1-r))$, its portion outside $\mathcal R$ has area at most
\begin{align*}
 |\Omega_r\setminus\mathcal R|
 &\le \pi\log\frac{1+r}{1-r}-WP_0\\
 &=(\pi-W)L_r+O_\varepsilon(1)
  =2\varepsilon L_r+O_\varepsilon(1).
\end{align*}
The energy integrand is bounded above by $1$ on this remaining portion. Together with \eqref{rect_bound} and $P_0=L_r+O_\varepsilon(1)$, this gives the desired estimate on the whole region:
\begin{align}
 \mathcal E_\lambda(b;\Omega_r)
 &\le \mathcal E_\lambda(b;\mathcal R)+|\Omega_r\setminus\mathcal R|\notag\\
 &\le \big(4m_\lambda(W)+2\varepsilon\big)L_r
              +O_\varepsilon(1).\label{omega_bound}
\end{align}
Inserting \eqref{omega_bound} into \eqref{conformal_energy}, and using the unit mass of $\sigma$, we find
\[
 \frac{1}{2\pi}\int_{\D_r}\chi_\lambda'(B)
 (\nabla B\cdot\nabla Y-|\nabla B|^2)\dd A
 \le \left(\frac{2m_\lambda(W)}{\pi}
            +\frac{\varepsilon}{\pi}\right)L_r+O_\varepsilon(1).
\]
All constants in this inequality are independent of the pair $(f,g)$. For fixed $\lambda$, the substitution $t=Wv$ gives
$m_\lambda(W)=\max_{0\le v\le1}(1-v)\chi_\lambda(Wv)$, which is continuous in $W$ by uniform continuity on compact intervals. As $\varepsilon\to0^+$, $W\to\pi$, and $2m_\lambda(\pi)/\pi=C_\lambda$ by \eqref{Clambda}. Given any $\tau>0$, first choose $\varepsilon$ so that the coefficient of $L_r$ is at most $C_\lambda+\tau/2$, and then take $r$ sufficiently close to $1$ so that $|O_\varepsilon(1)|\le\tau L_r/2$. This gives \eqref{innerbound} with an error uniform over the admissible pairs.
\end{proof}

The case $\lambda=0$ of Lemmas \ref{green} and \ref{inner} identifies the sharp constant of $I(r)$. In fact, for $t\ge\pi/2$, $(1-t/\pi)\chi_0(t)=1-t/\pi$ is decreasing, and on $[0,\pi/2]$ substitution $t=\pi(1-s)/2$ gives $C_0=C_*$. For the pair $g=k$, $f=f_s$ in \eqref{background}, one computes
\[
 |q_s(z)|\Rea p_s(z)=\frac{(1+s)|z|\cos(s\arg(1-z))}{|1-z|\,|1-(1-z)^{1+s}|}.
\]
For $z=re^{i\theta}$, let $\delta=1-r$ and choose a fixed small $\theta_0>0$. On $\delta\le|\theta|\le\theta_0$ the identity for $|1-re^{i\theta}|^2$ and the argument formula for $1-e^{i\theta}$ give
\begin{align*}
 |1-re^{i\theta}|&=|\theta|\left(1+O\left(\delta/|\theta|+|\theta|\right)\right),\\
 \arg(1-re^{i\theta})&=-\tfrac\pi2\operatorname{sgn}\theta
                    +O(\delta/|\theta|+|\theta|).
\end{align*}
For the argument estimate, the arguments of $1-e^{i\theta}$ and $1-re^{i\theta}$ differ by at most $C\delta/|\theta|$: when this ratio is small, use the mean value estimate for the argument of a nonzero complex number, and for ratios bounded below use the fact that both arguments lie in $[-\pi/2,\pi/2]$. Also,
$|1-(1-z)^{1+s}|^{-1}=1+O_s(|1-z|^{1+s})$ in a sufficiently small neighborhood of $1$. Combining these estimates (and the comparability of $|1-re^{i\theta}|$ with $|\theta|$ on this range), we have
\[
 |q_s(z)|\Rea p_s(z)
 =\frac{(1+s)\cos(\pi s/2)}{|\theta|}
        +O_s\left(1+\frac{\delta}{\theta^2}\right).
\]
Its error term has bounded integral, because $\delta\int_\delta^{\theta_0}t^{-2}\dd t\le1$. On $|\theta|\le\delta$, the integrand is bounded by $C_s/\delta$, giving a contribution $O_s(1)$. Away from $|\theta|\le\theta_0$, \eqref{fslower} bounds the integrand uniformly as $r\to1^-$. Therefore
\begin{equation}\label{sharpI}
 I(f_s,k;r)=C(s)\log\frac1{1-r}+O_s(1).
\end{equation}
Taking $s=s_*$ in \eqref{sharpI}, and combining this with the upper estimate for $\lambda=0$, proves the following sharp asymptotic result for the positive integral.
\begin{corollary}\label{Icor}
The positive weighted integral in \eqref{Idef} satisfies
\[
 \lim_{r\to1^-}\frac{\sup_{f,g} I(f,g;r)}{\log(1/(1-r))}=C_*.
\]
\end{corollary}
The supremum is over the pairs satisfying \eqref{rep}. Although the constant agrees with that in \eqref{lowerlimit}, the result for $I(r)$ alone does not give a sharp upper estimate for $M_n$, because of the additional term in \eqref{basicbound}.

\section{The oscillatory term and the universal estimate}\label{sec_oscillatory}
In order to estimate the logarithmic coefficients themselves, we must account for $J_n(r)$ in \eqref{decomp}. We use two radii separated by an annulus in which the energy of the higher Taylor coefficients is concentrated. This separation allows a portion of the negative Dirichlet term in \eqref{greenineq} to be retained. Let
\begin{equation}\label{radii}
 r_0=\exp(-1/(n\log n)),\quad r(u)=r_0\exp(-u/n),\quad
 h=\left\lfloor\frac{n}{(\log n)^3}\right\rfloor,\quad
 R=\exp(- (\log n)^4/n).
\end{equation}
Here $u\ge0$ is fixed and $n$ tends to infinity. For $n$ sufficiently large, $R<r(u)\le r_0<1$. Write
\[
 D_H(r)=\sum_{j>h}j|\Delta_j|^2r^{2j}
\]
for the part of $D(r)$ coming from indices exceeding $h$. The following estimate retains this high-index energy in addition to the positive integral $I$. Its dependence on $\lambda$ will be important in the last step of the proof.

\begin{lemma}\label{collar}
For $\lambda\in[0,1]$ and fixed $u\ge0$, uniformly over the admissible pairs,
\begin{equation}\label{collarineq}
 I(r(u))+2\lambda D_H(r(u))\le C_\lambda\log n+o(\log n).
\end{equation}
\end{lemma}
\begin{proof}
Write $r=r(u)$. Split the integral of \eqref{greenineq} at the circle $|z|=R$. By Lemma \ref{inner}, its portion over $\D_R$, including the factor $1/(2\pi)$, is at most $C_\lambda\log n+o(\log n)$, since $\log(1/(1-R))=\log n+O(\log\log n)$. On the outer annulus, the mixed term is bounded above by
\[
 2\sqrt{(D(r)-D(R))(E(r)-E(R))},
\]
by Cauchy--Schwarz and $0\le\chi_\lambda'\le1$. To check the magnitudes, observe that $1-r^2\asymp(u+1/\log n)/n$ and $1-R^2\asymp(\log n)^4/n$ for fixed $u\ge0$. These follow from $1-e^{-t}\asymp t$ for small positive $t$. In particular \eqref{Denergy} and \eqref{Ebound} give $D(r)=O(\log n)$. Also $|\eta_j|\le1/j$ gives
\[
 E(r)-E(R)\le\sum_{j\ge1}\frac{r^{2j}-R^{2j}}{j}
 =\log\frac{1-R^2}{1-r^2}=O(\log\log n).
\]
Thus the mixed term is $O(\sqrt{\log n\log\log n})=o(\log n)$. The negative term on the outer annulus is at most $-2\lambda(D(r)-D(R))$, since
\[
 \frac1{2\pi}\int_{R<|z|<r}|\nabla B|^2\dd A
 =2(D(r)-D(R))
\]
and $\chi_\lambda'(B)\ge\lambda$. Moreover,
\[
 D_H(R)\le(R/r)^{2h}D_H(r)=o(1),
\]
since
\[
 \log (R/r)^{2h}
 =-\frac{2h}{n}\left((\log n)^4-u-\frac1{\log n}\right)
 =-2\log n+o(1),
\]
and $D_H(r)\le D(r)=O(\log n)$. All summands in $D(r)$ are nonnegative and nondecreasing in $r$. Hence the contribution with $j\le h$ to $D(r)-D(R)$ is nonnegative, so
$D(r)-D(R)\ge D_H(r)-D_H(R)=D_H(r)-o(1)$.
Substituting the inner disk estimate and the two annular estimates into \eqref{greenineq} gives \eqref{collarineq}.
\end{proof}

To control $J_n$ we use an exact area identity rather than an estimate of its absolute integral on the circle. For $|w|\le1$, set
\[
 Q_r(w)=Q(rw),\qquad \Psi_r(w)=\exp(Q_r(w)-\overline{Q_r(w)})=e^{2iB(rw)}.
\]
Thus $|\Psi_r|=1$ and $\partial_w\Psi_r=Q_r'\Psi_r$. Define
\[
 J_{S,n}(r)=\avg{\overline{S(re^{i\theta})}\Psi_r(e^{i\theta})e^{-in\theta}}.
\]
The next identity expresses the oscillatory term as the sum of a term depending explicitly on $S$ and an area integral. The latter contains the factor $\bar w^{\,n}$; its radial decay is instrumental in obtaining an upper constant strictly smaller than $1/2$.

\begin{lemma}\label{area}
The oscillatory term satisfies
\begin{equation}\label{areaf}
 J_n(r)=J_{S,n}(r)-\frac1\pi\int_{\D}\bar w^{\,n}|Q_r'(w)|^2\Psi_r(w)\dd A(w).
\end{equation}
For the radii \eqref{radii} and $u\ge0$ fixed, it follows that
\begin{equation}\label{Jbound}
 \tfrac12 |J_n(r(u))|\le 2\sum_{j>h}\frac{2j}{n+2j}j|\Delta_j|^2 r(u)^{2j}+o(\log n).
\end{equation}
\end{lemma}
\begin{proof}
On $|w|=1$, $H(rw)=S(rw)-wQ_r'(w)$, and hence
\[
 \overline{H(rw)}\Psi_r(w)=\overline{S(rw)}\Psi_r(w)+\bar w\,\partial_{\bar w}\Psi_r(w).
\]
Let $v_\ell(\rho)=\langle\Psi_r(\rho e^{i\theta})e^{-i\ell\theta}\rangle$. We use the Wirtinger derivatives $\partial_w=\tfrac12(\partial_x-i\partial_y)$ and $\partial_{\bar w}=\tfrac12(\partial_x+i\partial_y)$ for $w=x+iy$. For $w=\rho e^{i\theta}$ they satisfy
\[
 \bar w\partial_{\bar w}=\tfrac12(\rho\partial_\rho+i\partial_\theta),
 \qquad
 \partial_w=\tfrac12e^{-i\theta}(\partial_\rho-i\rho^{-1}\partial_\theta).
\]
Thus, differentiation and integration by parts in $\theta$ show that the $n$th Fourier coefficient of $\bar w\partial_{\bar w}\Psi_r$ on $|w|=1$ is
\begin{align*}
 \frac1{2\pi}\int_{-\pi}^{\pi}\tfrac12(\partial_\rho+i\partial_\theta)
       \Psi_r(\rho e^{i\theta})\big|_{\rho=1}e^{-in\theta}\dd\theta
 =\tfrac12(v_n'(1)-nv_n(1)).
\end{align*}
The boundary term in the angular integration vanishes because the functions are periodic. Also $\partial_{\bar w}\Psi_r=-\overline{Q_r'}\Psi_r$, by analyticity of $Q_r$, and $\partial_w\overline{Q_r'}=0$. As the Laplacian is $\Delta_w=4\partial_w\partial_{\bar w}$, we obtain
\[
 \Delta_w\Psi_r=-4|Q_r'|^2\Psi_r,
\]
where $\Delta_w$ is the planar Laplacian. Writing its $n$th Fourier coefficient at radius $\rho$ as $[\Delta_w\Psi_r]_n(\rho)$, the polar formula for the Laplacian gives
\[
 [\Delta_w\Psi_r]_n(\rho)=
 v_n''(\rho)+\frac1\rho v_n'(\rho)-\frac{n^2}{\rho^2}v_n(\rho).
\]
Multiplication by $\rho^{n+1}$ puts the right side in divergence form, namely
\[
 \frac{\dd}{\dd\rho}\left(\rho^{n+1}\left(v_n'(\rho)-\frac n\rho v_n(\rho)\right)\right)
 =\rho^{n+1}[\Delta_w\Psi_r]_n(\rho).
\]
For $r<1$, $\Psi_r$ is smooth on a neighborhood of $\overline\D$, and $v_n$ and its radial derivative are bounded as $\rho\to0^+$. Since $n\ge1$, the expression inside the derivative tends to zero as $\rho\to0^+$. Integrating in $\rho$ from $0$ to $1$ yields
\begin{align*}
 \tfrac12(v_n'(1)-nv_n(1))
 &=\tfrac12\int_0^1\rho^{n+1}[\Delta_w\Psi_r]_n(\rho)\dd\rho\\
 &=-\frac1\pi\int_{\D}\bar w^{\,n}|Q_r'|^2\Psi_r\dd A,
\end{align*}
which proves \eqref{areaf}.

For the estimate of $J_{S,n}$, put $v_\ell=v_\ell(1)$. For $\ell\ge1$, let $a_\ell(\rho)$ denote the $(\ell-1)$st Fourier coefficient of $\partial_w\Psi_r$ on $|w|=\rho$. Using the expression for $\partial_w$ above and integrating by parts in $\theta$ once more, we obtain $a_\ell(\rho)=\tfrac12(v_\ell'(\rho)+\ell v_\ell(\rho)/\rho)$. Multiplying the resulting differential equation by $\rho^\ell$ and integrating over $(0,1)$ (the contribution from zero is again zero as $\ell\ge1$) gives
\[
 v_\ell'(\rho)+\frac\ell\rho v_\ell(\rho)=2a_\ell(\rho),\qquad
 v_\ell=2\int_0^1\rho^\ell a_\ell(\rho)\dd\rho.
\]
By Cauchy--Schwarz,
\begin{align*}
 |v_\ell|^2
 &\le4\left(\int_0^1\rho^{2\ell-1}\dd\rho\right)
       \left(\int_0^1\rho|a_\ell(\rho)|^2\dd\rho\right)\\
 &=\frac{2}{\ell}\int_0^1\rho|a_\ell(\rho)|^2\dd\rho.
\end{align*}
For each $\rho\in(0,1)$, the $a_\ell(\rho)$ are among the Fourier coefficients of $\partial_w\Psi_r$ and therefore
$\sum_{\ell\ge1}|a_\ell(\rho)|^2\le(2\pi)^{-1}\int_{-\pi}^{\pi}|\partial_w\Psi_r(\rho e^{i\theta})|^2\dd\theta$ by Parseval's identity. Multiplying by $2\rho$ and integrating (all terms in the sum are nonnegative), we get
\begin{equation}\label{venergy}
 \sum_{\ell\ge1}\ell|v_\ell|^2\le\frac1\pi\int_{\D}|\partial_w\Psi_r|^2\dd A=4D(r).
\end{equation}
Since $S=1+2\sum_{j\ge1}j\eta_j z^j$ and $|v_n|\le1$, we get
\begin{align*}
 |J_{S,n}(r)|&=\left|v_n+2\sum_{j\ge1}j\bar\eta_j r^jv_{n+j}\right|\\
 &\le1+2\left(\sum_{j\ge1}\frac{r^{2j}}{n+j}\right)^{1/2}
           \left(\sum_{j\ge1}(n+j)|v_{n+j}|^2\right)^{1/2}.
\end{align*}
For $r\le r_0$, splitting the first sum into three ranges gives
\begin{align*}
 \sum_{j\ge1}\frac{r^{2j}}{n+j}
 &\le\sum_{1\le j\le n}\frac1n
 +\sum_{n<j\le n\log n}\frac1j
 +\sum_{j>n\log n}\frac{e^{-2j/(n\log n)}}{j}\\
 &= O(1)+O(\log\log n)+O(1).
\end{align*}
Here, in the last range the summand is at most $(n\log n)^{-1}e^{-2j/(n\log n)}$, and the geometric series is bounded by an absolute constant after multiplication by $(n\log n)^{-1}$. By \eqref{venergy} and \eqref{Denergy}, the square of the second factor is at most $4D(r)=O(\log n)$. Thus
\begin{equation}\label{JSsmall}
 J_{S,n}(r)=O(\sqrt{\log n\log\log n})=o(\log n),\qquad r=r(u).
\end{equation}
In the area term of \eqref{areaf} use $|\Psi_r|=1$ and the expansion $Q_r(w)=2\sum_{j\ge1}\Delta_j r^jw^j$. For $|w|=\rho$, Parseval gives $(2\pi)^{-1}\int_{-\pi}^{\pi}|Q_r'(\rho e^{i\theta})|^2\dd\theta
 =4\sum_{j\ge1}j^2|\Delta_j|^2r^{2j}\rho^{2j-2}$. All terms are nonnegative, so we may integrate the series against $2\rho^{n+1}\dd\rho$. In view of $\int_0^1\rho^{n+2j-1}\dd\rho=1/(n+2j)$, we obtain
\[
 \frac1\pi\int_{\D}|w|^n|Q_r'(w)|^2\dd A(w)
 =8\sum_{j\ge1}\frac{j^2}{n+2j}|\Delta_j|^2r^{2j}.
\]
The part with $j\le h$ is bounded by $8(h/n)D(r)=o(1)$. Combining this estimate with \eqref{areaf} and \eqref{JSsmall} proves \eqref{Jbound}.
\end{proof}

We now combine the retained Dirichlet energy from Lemma~\ref{collar} with the frequency-dependent weight in Lemma~\ref{area}. Introducing a positive measure on the indices normalized by $n$ permits us to use the inequalities at two distinct radii.

\begin{proof}[Proof of Theorem~\ref{thm_universal}]
Define
\begin{equation}\label{nuenergy}
 A_n=\frac{n|\gamma_n(f)|r_0^n}{\log n},\qquad
 \nu_n=\frac{2}{\log n}\sum_{j>h}j|\Delta_j|^2r_0^{2j}\,\delta_{j/n}.
\end{equation}
The symbol $\delta_x$ in this formula denotes unit point mass at $x\in(0,\infty)$. By \eqref{Denergy}, the total mass is $\nu_n((0,\infty))=2D_H(r_0)/\log n=O(1)$ uniformly. For every fixed $\lambda\in[0,1]$ and $u\ge0$, \eqref{basicbound} and \eqref{collarineq} yield
\[
 n|\gamma_n(f)|r(u)^n\le
 C_\lambda\log n-2\lambda D_H(r(u))+\tfrac12|J_n(r(u))|+o(\log n).
\]
Using \eqref{Jbound} on the last term, we have
\[
 n|\gamma_n(f)|r(u)^n\le C_\lambda\log n+
 2\sum_{j>h}\left(\frac{2j}{n+2j}-\lambda\right)
      j|\Delta_j|^2r(u)^{2j}+o(\log n).
\]
Divide by $\log n$ and use $r(u)^n=r_0^ne^{-u}$ and
$r(u)^{2j}=r_0^{2j}e^{-2u(j/n)}$. This is precisely
\begin{equation}\label{paramineq}
 A_n e^{-u}\le C_\lambda+\int_0^\infty
 \left(\frac{2x}{1+2x}-\lambda\right)e^{-2ux}\dd\nu_n(x)+o(1),
\end{equation}
for each fixed $u\ge0$ and $\lambda\in[0,1]$. The error is uniform over the admissible pairs. At $u=0$ and $\lambda=1$ we have $C_1=1/2$, so
\begin{equation}\label{endpoint}
 \int_0^\infty\frac{\dd\nu_n(x)}{1+2x}\le\frac12-A_n+o(1).
\end{equation}
If $0<\lambda<1$ and $u>0$, an elementary maximization gives
\begin{equation}\label{rational}
 \left(\frac{2x}{1+2x}-\lambda\right)e^{-2ux}
 \le\frac{K_\lambda(u)}{1+2x}\qquad (x\ge0).
\end{equation}
Indeed, after multiplication by $1+2x$, let $y=2x$ and consider $\varphi(y)=((1-\lambda)y-\lambda)e^{-uy}$ for $y\ge0$. Its derivative is
\[
 \varphi'(y)=\big((1-\lambda)+u\lambda-u(1-\lambda)y\big)e^{-uy},
\]
which changes sign from positive to negative at $y_0=1/u+\lambda/(1-\lambda)$. At this point
$\varphi(y_0)=(1-\lambda)e^{-1-u\lambda/(1-\lambda)}/u=K_\lambda(u)$.
This proves \eqref{rational}. Inserting \eqref{rational} in \eqref{paramineq} and applying \eqref{endpoint}, we obtain
\[
 A_n e^{-u}\le C_\lambda+K_\lambda(u)(1/2-A_n)+o(1).
\]
Consequently
\[
 A_n\le\frac{C_\lambda+K_\lambda(u)/2}{e^{-u}+K_\lambda(u)}+o(1).
\]
Since $r_0^n=e^{-1/\log n}\to1$ and the error is uniform over all admissible pairs, for any prescribed $\epsilon>0$ the inequality holds with the error at most $\epsilon$ for all sufficiently large $n$ and for every $f\in\K$. Taking the supremum over $f$ and then passing to the upper limit proves \eqref{universal}.

For completeness, choose $\lambda=11/20$. Put $\alpha=\arccos\lambda$ and $\beta=\sin\alpha-\lambda\alpha$. On $[\alpha,\pi]$ one has $\chi_\lambda(t)=\lambda t+\beta$. The function $(1-t/\pi)\chi_\lambda(t)$ is concave on $[0,\pi]$, because its second derivative in each of the two intervals is $(1-t/\pi)\chi_\lambda''(t)-2\chi_\lambda'(t)/\pi\le0$ and its first derivative is continuous at $\alpha$. For this choice of $\lambda$, $\alpha<\pi/3$ and $\alpha+\tan\alpha<\pi/3+\sqrt3<\pi$. Hence $t_0=(\pi-\beta/\lambda)/2>\alpha$, so the maximum is attained at $t_0$ on the affine branch. Substitution yields the exact expression
\begin{equation}\label{Cexplicit}
 C_{11/20}=\frac{(\lambda\pi+\beta)^2}{2\lambda\pi^2},\qquad \lambda=11/20.
\end{equation}
Taking $u=57/500$ in \eqref{universal} gives
\begin{equation}\label{UpExplicit}
 \Cupper=\frac{\dfrac{(\lambda\pi+\beta)^2}{2\lambda\pi^2}
                   +\tfrac12 K_\lambda(u)}{e^{-u}+K_\lambda(u)}
       =0.467291406664\ldots,
 \qquad (\lambda,u)=(11/20,57/500).
\end{equation}
The claimed upper estimate follows from the exact expression in \eqref{UpExplicit}; the decimal is given for comparison. No assertion is made that the chosen values of $\lambda$ and $u$ are jointly optimal.
\end{proof}

\section{The remaining asymptotic problem}\label{sec_concluding}
For an arbitrary pair $(f,g)$ satisfying \eqref{rep}, let $q(z)=g(z)/f(z)=\sum_{j\ge0}q_jz^j$ and let $\mu$ be the Herglotz measure of $p$. Multiplication of its power series by $q$ gives the exact identity
\begin{equation}\label{direct}
 n\gamma_n(f)=\frac{q_n}{2}+\int_{-\pi}^{\pi}e^{-in\theta}
       \sum_{j=0}^{n-1}q_je^{ij\theta}\dd\mu(\theta).
\end{equation}
Only a finite sum occurs on the right, so no boundary regularity assumptions on the functions or on the measure are required. For the displaced measures of Theorem \ref{thm_transport}, Lemma \ref{approx} replaces the nonlinear quotient by $q_s$ at a bounded coefficient error. The leading integral is then explicitly controlled by \eqref{mastereq} and \eqref{massmoment}. In the general case, the quotient $q$ depends on both $g$ and $p$, and an analogous comparison is not presently available.

As the lower and upper bounds in \eqref{bracket} do not coincide, the remaining issue is whether the sharp constant found in the displaced-measure family (and also in Corollary~\ref{Icor}) is the asymptotic constant for the whole class. This leads to the following conjecture.
\begin{conjecture}\label{conj}
For the class $\K$,
\[
 \lim_{n\to\infty}\frac{nM_n}{\log n}
 =\max_{0\le s\le1}\frac{(1+s)\cos(\pi s/2)}{\pi}.
\]
\end{conjecture}
By Theorem \ref{thm_transport}, it suffices to prove the matching universal upper estimate. One sufficient (possibly stronger) form of this estimate, directly in terms of the Herglotz measure and the Taylor polynomials of $q$, is
\begin{equation}\label{sufficient}
 \frac{|q_n|}{2}+\int_{-\pi}^{\pi}\left|\sum_{j=0}^{n-1}q_je^{ij\theta}\right|\dd\mu(\theta)
 \le C_*\log n+o(\log n)
\end{equation}
with the error uniform over all admissible pairs. An affirmative answer to \eqref{sufficient} would prove Conjecture \ref{conj} by \eqref{direct}. We do not assert that \eqref{sufficient} is necessary or that it holds.

The two approaches in the paper address distinct parts of the problem. Discretization gives an explicit sequence with the candidate constant and a bounded error, as well as an exact leading bound for the families $\mathcal M_n(s,A)$ when $A\ge2\pi$. The Dirichlet-integral argument controls the full class, including arbitrary associated starlike functions and measures that need not be close to a power-law measure. It gives the upper constant $\Cupper$ rather than $C_*$. In particular, Corollary \ref{Icor} does not justify replacing $\Cupper$ by $C_*$ in \eqref{bracket}; the oscillatory term in \eqref{decomp} would still need to be controlled in relation to the positive integral. The existence of the limit for the full class, and the equality conjectured above, remain unresolved by these estimates.

\end{document}